\documentclass[11pt,a4paper]{article}
\usepackage[T1]{fontenc}
\usepackage[utf8]{inputenc}
\usepackage{lmodern,amsmath,amssymb,amsthm,mathtools,microtype}
\usepackage{booktabs,graphicx,caption,enumitem,xcolor,fancyhdr,tikz}
\usetikzlibrary{arrows.meta}
\usepackage[top=24mm,bottom=24mm,left=24mm,right=24mm,headheight=15pt,headsep=6mm]{geometry}
\usepackage[bookmarksnumbered=true,bookmarksopen=true]{hyperref}
\definecolor{ink}{HTML}{142E42}
\definecolor{accent}{HTML}{00615F}
\definecolor{rust}{HTML}{AA4724}
\definecolor{tint}{HTML}{ECF5F3}
\hypersetup{colorlinks=true,linkcolor=accent,citecolor=accent,urlcolor=accent,
 pdftitle={Which coins admit cyclic races?},pdfauthor={Søren Riis}}
\renewcommand{\arraystretch}{1.15}
\setlist{itemsep=2pt,topsep=4pt,leftmargin=1.7em}
\newtheorem{theorem}{Theorem}

\newtheorem*{localmeasure}{Theorem (local measure)}

\newcommand{\E}{\mathbb E}
\newcommand{\Pp}{\mathbb P}
\newcommand{\w}[1]{\mathtt{#1}}
\newcommand{\ask}[1]{\par\medskip\noindent{\color{accent}\bfseries #1}\enspace}
\newcommand{\lead}[1]{\par\medskip\noindent{\color{accent}\bfseries #1.}\enspace}
\newcommand{\topic}[2]{\clearpage\markboth{}{#1}\section[#2]{\color{ink}#2}}

\newcommand{\panel}[1]{\par\smallskip\noindent\begingroup\setlength{\fboxsep}{9pt}\colorbox{tint}{\parbox{\dimexpr\linewidth-2\fboxsep\relax}{#1}}\endgroup\par\smallskip}
\newcommand{\doi}[2]{\href{https://doi.org/#1}{#2}}

\definecolor{coolgrey}{HTML}{496073}
\definecolor{lightline}{HTML}{BBCFCF}
\definecolor{edgepale}{HTML}{DCEFEA}
\definecolor{warmtint}{HTML}{FCF2E9}
\newcommand{\framehead}[3]{%
 \fill[tint] (0,0) rectangle (161,-9);
 \draw[accent,line width=.68pt] (0,0) rectangle (161,-#1);
 \draw[accent!50,line width=.35pt] (0,-9)--(161,-9);
 \node[anchor=west,text=accent,font=\small\bfseries] at (3.3,-4.5) {Figure \thefigure.};
 \node[anchor=west,text=ink,font=\bfseries] at (23.5,-4.5) {#2};
 \node[anchor=east,text=accent,font=\sffamily\small] at (157.7,-4.5) {#3};
}
\tikzset{racechart/.style={x=1mm,y=1mm,inner sep=0pt,outer sep=0pt,
    every node/.style={text=ink},line cap=round,line join=round},
 racevertex/.style={circle,draw=accent,line width=.85pt,fill=white,
    minimum size=7.2mm,font=\large},
 racearrow/.style={-{Stealth[length=2.5mm,width=1.95mm]},line width=1.03pt,
    draw=accent,shorten <=.9mm,shorten >=.9mm},
 racelabel/.style={font=\sffamily\footnotesize\bfseries,text=coolgrey},
 role/.style={font=\normalsize,text=accent},
 rowfont/.style={font=\ttfamily\fontsize{14}{15}\selectfont}}
\newlength{\bitstep}
\newcommand{\targetrow}[5]{
  \node[role] at (7,#1) {$#2$};
  \begin{scope}[shift={(15,#1)},x=\bitstep,y=1mm]
   \fill[edgepale] (-.06,-2.7) rectangle (#4,2.7);
   \fill[edgepale] ({16-#4},-2.7) rectangle (16.06,2.7);
   \draw[accent,line width=.5pt] (0,-2.7)--(#4,-2.7) ({16-#4},-2.7)--(16,-2.7);
   \node[anchor=west,rowfont] at (0,0) {#3};
  \end{scope}
  \node[font=\small] at (73,#1) {$#4$};
  \node[font=\small,anchor=east] at (100,#1) {$#5$};
}
\newcommand{\triangleplate}{%
\par\smallskip\noindent
\refstepcounter{figure}\label{triex}%
\settowidth{\bitstep}{\ttfamily\fontsize{14}{15}\selectfont 0}%
\makebox[\linewidth][c]{\begin{tikzpicture}[racechart]
 \framehead{66}{The smallest equal-length triangle}{16 bits per word}
 \node[racelabel,anchor=west] at (4,-14) {Word};
 \node[racelabel,anchor=west] at (15,-14) {Matching ends shaded};
 \node[racelabel] at (73,-14) {Border length};
 \node[racelabel,anchor=east] at (100,-14) {Margin};
 \draw[lightline,line width=.4pt] (4,-17.1)--(101,-17.1);
 \targetrow{-21.8}{A}{0111000000000111}{4}{1.19}
 \targetrow{-29.6}{B}{0000011111000001}{6}{2.06}
 \targetrow{-37.4}{C}{0001100001100011}{5}{13.88}
 \draw[lightline,line width=.4pt] (105,-12)--(105,-41);
 \node[racevertex] (A) at (133,-15.7) {$A$};
 \node[racevertex] (B) at (149,-36) {$B$};
 \node[racevertex] (C) at (117,-36) {$C$};
 \draw[racearrow] (A)--(B);
 \draw[racearrow] (B)--(C);
 \draw[racearrow] (C)--(A);
 \draw[lightline] (4,-43)--(157,-43);
 \node[anchor=west,font=\small] at (4,-47.8) {For $\alpha<p<\beta$, $A$ beats $B$, $B$ beats $C$ and $C$ beats $A$. No shorter equal-length triple works.};
 \node[anchor=west,font=\small] at (4,-54.5) {$\alpha=0.381961699398\mathbf{464932515243}\ldots$};
 \node[anchor=west,font=\small] at (4,-61.0) {$\beta\,=0.381961699398\mathbf{489724468929}\ldots$};
 \draw[lightline] (79,-51.5)--(79,-63.3);
 \node[anchor=west,font=\small] at (84,-54.5) {Take $p_0=1\,722\,331/4\,509\,172$.};
 \node[anchor=west,font=\small] at (84,-61) {Each margin is $10^{17}(W_{p_0}-1/2)$, rounded.};
\end{tikzpicture}}\par\smallskip}
\newcommand{\fourrow}[5]{%
 \node[role] at (7,#1) {$#2$};
 \node[anchor=west,font=\ttfamily\fontsize{12}{13}\selectfont] at (17,#1) {#3};
 \node[font=\small] at (52,#1) {$#4$};
 \node[font=\small] at (71,#1) {$#2\to#5$};}
\newcommand{\fourplate}{%
\par\smallskip\noindent\refstepcounter{figure}\label{fourex}%
\makebox[\linewidth][c]{\begin{tikzpicture}[racechart]
 \framehead{63}{A minimal four-cycle}{Maximum length 9}
 \node[racelabel,anchor=west] at (4,-13.3) {Word};
 \node[racelabel,anchor=west] at (17,-13.3) {Target};
 \node[racelabel] at (52,-13.3) {Length};
 \node[racelabel] at (71,-13.3) {Win};
 \draw[lightline,line width=.4pt] (4,-16.2)--(80,-16.2);
 \fourrow{-20.2}{A}{101110}{6}{B}
 \fourrow{-26.8}{B}{1010010}{7}{C}
 \fourrow{-33.4}{C}{10000010}{8}{D}
 \fourrow{-40.0}{D}{001000000}{9}{A}
 \draw[lightline] (84,-12)--(84,-46);
 \node[racevertex] (A) at (95,-16.7) {$A$};
 \node[racevertex] (B) at (148,-16.7) {$B$};
 \node[racevertex] (C) at (148,-39.7) {$C$};
 \node[racevertex] (D) at (95,-39.7) {$D$};
 \draw[racearrow] (A)--(B);
 \draw[racearrow] (B)--(C);
 \draw[racearrow] (C)--(D);
 \draw[racearrow] (D)--(A);
 \node[font=\large] at (121.5,-25.7) {$p=0.38058$};
 \node[font=\sffamily\footnotesize,text=accent] at (121.5,-31.5) {Each arrow is a strict win.};
 \node[anchor=west,font=\footnotesize,text=coolgrey] at (4,-45.7) {No four-cycle uses only words of at most eight bits.};
 \draw[lightline] (4,-49.2)--(157,-49.2);
 \node[anchor=west,font=\small] at (4,-53.6) {This cycle occurs exactly for $\gamma<p<\delta$. At $\gamma$, $C$ and $D$ tie. At $\delta$, $D$ and $A$ tie.};
 \node[anchor=west,font=\small] at (4,-59.5) {$\gamma=0.380576928519751749730069\ldots$};
 \node[anchor=west,font=\small] at (84,-59.5) {$\delta=0.380591601518322583276223\ldots$};
\end{tikzpicture}}\par\smallskip}

\renewcommand{\sectionmark}[1]{}

\newcommand{\A}{\mathcal A}

\newcommand{\guide}[1]{\par\vfill\noindent{\color{lightline}\rule{\linewidth}{.45pt}}\par\vspace{-3pt}\noindent{\sffamily\footnotesize\color{coolgrey}\textbf{Proofs.} #1\par}}
\newcommand{\statement}[2]{\panel{\textbf{\color{ink}#1.}\enspace #2}}

\renewcommand{\topic}[2]{\clearpage\markboth{}{#1}\section[#2]{\color{ink}#2}}
\makeatletter
\let\rowsinput\@@input
\makeatother
\begin{document}
\markboth{}{THE QUESTION}
\thispagestyle{plain}
\pdfbookmark[1]{Which coins admit cyclic races?}{title}
\begin{center}
{\fontsize{25}{29}\selectfont\bfseries\color{ink}Which coins admit cyclic races?\par}
\vspace{3pt}
{\large S\o ren Riis\footnotemark\par}
{\small\sffamily\color{coolgrey}Queen Mary University of London \quad$\cdot$\quad 20 December 2026}
\end{center}

\footnotetext{The opening cycle adapts the $(2,5,5)$ example of Riis and Paterson~\cite{RP}. For the companion, Lean proofs and computations see \href{https://doi.org/10.5281/zenodo.25448693}{\texttt{doi:10.5281/zenodo.25448693}}.}
\begin{abstract}
Two players toss independent coins of the same bias, each waiting for a chosen binary word. How short can the words be if each player in a circle beats the next? We count distinct \emph{profiles}, recording the length and number of ones of each prefix that is also a suffix.

The minimum common lengths for cycles on three to six profiles are
\textbf{16, 22, 28 and 32}. For every $m\ge3$ the length $6m-2$ is optimal if the words have equal letter counts and each profile has at most one entry left after deleting those shared by all $m$. At six, two remaining borders save two bits. For $m\ge8$ the same idea gives an upper bound of $3m+14$ bits per word. A computer-assisted census through 33 bits shows that in every equal-length cycle all words have the same number of ones.

Every open interval of biases admits $\Theta(n^5\log n)$ cyclic profile triples of length $n$ with a common composition and one proper border per word. Yet a positive measure of biases requires unequal lengths. Three unfair coins order all profiles strictly. We give a two-term estimate for the measure of cyclic biases on each side of all three. Selected results have been verified in Lean~4, including all 34 comparisons in the 16-, 22-, 28- and 32-bit examples.
\end{abstract}

\section[How short can a cycle be?]{\color{ink}How short can a cycle be?}
Each toss gives a one with probability $0.278$. Would you rather wait for two consecutive ones or five consecutive zeros? Take the two ones. If your opponent switches to a one followed by four zeros, you should switch to the very word you just beat.
\par\medskip
\noindent\makebox[\linewidth][c]{\begin{tikzpicture}[x=1mm,y=1mm,inner sep=0pt]
 \foreach \x/\word/\id in {0/11/a,41/00000/b,84/10000/c,125/11/d}{
 \node[font=\ttfamily\large,text=ink,fill=tint,inner xsep=2.3mm,inner ysep=1.35mm] (\id) at (\x,0) {\word};}
 \foreach \start/\finish/\score in {a/b/0.50282,b/c/0.50692,c/d/0.50274}{
 \draw[-{Stealth[length=2.3mm,width=1.8mm]},accent,line width=.8pt,shorten <=1mm,shorten >=1mm] (\start)--node[midway,above=1.3mm,text=accent,font=\small] {$\score$}(\finish);}
\end{tikzpicture}}\par\smallskip

\noindent Each arrow gives the winner's score in a separate race on independent streams. Write $p=\Pp(1)$, $q=1-p$ and $T_U$ for the toss completing the first occurrence of $U$. Giving half credit for a tie, put
\[
 W_p(U,V)=\Pp(T_U<T_V)+\tfrac12\Pp(T_U=T_V),\qquad
 U\to V\ \Longleftrightarrow\ W_p(U,V)>\tfrac12 .
\]
A cycle consists of distinct words at one bias. Each beats its successor and the last beats the first. What if all words must have \emph{the same length}?

Different words can have identical waiting laws. Reversing a word, for instance, preserves its profile of self-overlaps and hence every score. Let $N_m$ be the least common word length at which a cycle visits exactly $m$ distinct profiles, optimising over the bias.

\panel{\noindent{\color{ink}\bfseries How much does a second border buy?}\par
\smallskip
\begin{tabular*}{\linewidth}{@{\extracolsep{\fill}}lcccc@{}}\toprule
Distinct profiles $m$ & $3$ & $4$ & $5$ & $6$\\\midrule
Minimum under Theorem~\ref{packing}, $6m-2$ & 16 & 22 & 28 & 34\\
Unrestricted minimum $N_m$ & $\mathbf{16}$ & $\mathbf{22}$ & $\mathbf{28}$ & {\color{rust}$\mathbf{32}$}\\\bottomrule
\end{tabular*}\par\smallskip
The first three columns suggest a price of six extra bits per player. The fourth breaks the pattern. All six words still have the same numbers of zeros and ones. What changes is how their ends overlap (Figure~\ref{sixbox}).}

Why count profiles? The three words in Figure~\ref{triex}, followed by their reversals in the same order, already give a cycle of six distinct \emph{words} at length 16. It visits just three profiles.

\clearpage
\markboth{}{THE MAIN RESULT}
\pdfbookmark[2]{The 6m-2 theorem}{intropacking}
\section*{\color{ink}Why six more bits?}
A word can overlap itself. After seeing $\w{0101}$ we are halfway to seeing it again. After $\w{0011}$ we must start afresh. The two words have the same chance of occurring in a given block of four tosses, yet the distributions of their waiting times differ.

Call a nonempty prefix that is also a suffix a \emph{border}. Include the whole word and call every shorter border \emph{proper}. Record each border as a pair $(\text{length},\text{number of ones})$. The resulting \emph{profile} is $\{(2,1),(4,2)\}$ for $\w{0101}$ and $\{(4,2)\}$ for $\w{0011}$. In Section~2 we show why this list determines every race.

\panel{\noindent\textbf{\color{ink}The $\boldsymbol{6m-2}$ theorem}\hfill{\small\color{accent}Theorem~\ref{packing}, page~\pageref{packing}}\par\smallskip
Suppose a cycle of words of length $n$ visits $m\ge3$ distinct profiles.
\begin{enumerate}[leftmargin=1.65em,label=\textbf{\arabic*.},topsep=4pt,itemsep=2pt]
 \item All the words have the same numbers of zeros and ones.
 \item Delete the entries common to \emph{all} the profiles. Each list has at most one entry left.
\end{enumerate}
Then $\boldsymbol{n\ge6m-2}$. Conversely, every $n\ge6m-2$ works for some bias. Thus for $n\ge16$ the maximum number of distinct profiles in this class is $\lfloor(n+2)/6\rfloor$.}

\lead{What the second hypothesis allows}
These words cycle at $p=0.381964364193013$. Each word begins and ends with a zero and has six ones in total. The grey entries therefore occur in all three profiles. The highlighted ends show the border that distinguishes each word.
\begin{center}
\newcommand{\shadedbits}[1]{{\setlength{\fboxsep}{0pt}\colorbox{edgepale}{\color{accent}\strut#1}}}
\newcommand{\matchends}[2]{{\ttfamily\large\shadedbits{#1}#2\shadedbits{#1}}}
\newcommand{\oneleft}[1]{{\color{coolgrey}$(1,0)$}\quad{\color{accent}$\boldsymbol{#1}$}\quad{\color{coolgrey}$(18,6)$}}
\begingroup
\renewcommand{\arraystretch}{1.27}
\begin{tabular*}{.96\linewidth}{@{\extracolsep{\fill}}lccc@{}}
\toprule
 & Word & Profile & Win\\\midrule
$A$ & \matchends{01110}{00000000} & \oneleft{(5,3)} & $A\to B$\\
$B$ & \matchends{0000010}{1111}    & \oneleft{(7,1)} & $B\to C$\\
$C$ & \matchends{000110}{000011}   & \oneleft{(6,2)} & $C\to A$\\
\bottomrule
\end{tabular*}
\endgroup
\end{center}
Each word has two proper borders, yet only one entry remains in each list. The deletion is a way to compare the lists. We still compute the scores using the original words.

\lead{Where the six comes from}
Consider words of the same composition with one proper border each. In the examples attaining the bound, list the borders in order of increasing length. Their pairs of \emph{zero-counts and one-counts} are
\[
 (1,m),\quad (3,m-1),\quad\ldots,\quad (2m-1,1).
\]
The two copies of this border are disjoint, since an overlap would give a shorter border. The longest border requires $2(2m-1)$ zeros in its word, and the shortest requires $2m$ ones in \emph{another} word. Since the words have the same composition, both requirements hold in every word.
\[
 n\ \ge\ \underbrace{2(2m-1)}_{\text{zeros}}+\underbrace{2m}_{\text{ones}}=6m-2 .
\]
One more profile costs four more zeros and two more ones. Why can the borders be packed no closer? Section~\ref{geometry} shows that the border probabilities are so close that an integer determinant lies strictly between $-1$ and $1$. It must vanish, forcing the border counts onto a line. Common borders may allow the end copies to overlap, but the letters they require offset the saving.

\lead{Where the argument changes}
At six profiles the construction of Section~\ref{construction} uses 34 bits. Page~\pageref{sixbox} shows how to fit the six profiles into 32. Two words can now share the same longer border counts and still differ in the shorter ones.
\guide{Technical companion, \S\S16, 18--20 and Appendices A--C, N. The 18-bit triangle is in the length-18 catalogue. The displayed decimal is an exact rational bias.}

\topic{SELF-OVERLAP}{What the opponent can tell about a word}
In Penney's game~\cite{Penney} the players watch the same stream. With independent streams each player's profile alone determines the corresponding waiting-time distribution.

With Mike Paterson~\cite{RP} I showed that on every unfair coin a word with a longer mean waiting time can win. Could there still be \emph{some} consistent ranking of the words? Arihant Bansal~\cite{AB} found such a coin. We return to it in Section~\ref{arith}.

\lead{A sufficient statistic}
Write $u$ for the probability of the word $U$ in a fixed block of length $n$. Put $h_{U,j}=1/\Pp(U_1\cdots U_j)$ at a border length $j$ and zero elsewhere. Conditioning a copy on the first occurrence gives the classical overlap formula~\cite{GO,Li,Blom82,BT}
\[
 \E z^{T_U}=\frac{uz^n}{(1-z)u\sum_{j=1}^n h_{U,j}z^{n-j}+uz^n},
 \qquad \mu_U=\E T_U=\sum_j h_{U,j}.
\]
Indeed, a second copy $s<n$ steps later requires a border of length $n-s$ and has conditional probability $u h_{U,n-s}$. At larger separations the probability is $u$. Summing the convolution gives the formula. Thus words with the same profile play identically against every opponent.

\lead{The short races}
Riis and Paterson~\cite[Theorems 40--43]{RP} classified triangles through maximum length eight. Below fairness the extension to ten gives the following cumulative counts, identifying cyclic rotations. Complementing every bit reflects the bias about $1/2$.
\begin{center}\small
\begin{tabular}{@{}lrrrrrrr@{}}\toprule
Maximum length &4&5&6&7&8&9&10\\\midrule
Profiles &21&39&66&108&170&264&392\\
Cyclic profile triples &0&1&6&9&16&30&66\\
Literal triples &0&2&19&31&71&315&2\,295\\\bottomrule
\end{tabular}
\end{center}
Each of the 66 triples has a single winning interval below fairness. Reversing $\w{10000}$ accounts for the second literal triple at length five. Four players must wait longer. To see this, sweep the bias across the pairwise ties. Through length eight each strongly connected component has size at most three, and through ten at most four. Repeating a profile on a four- or five-cycle would force a tie or opposite wins against the same opponent. With lengths free, the least possible maximum word length is five for three players and nine for four (Figure~\ref{fourex}). For five players the lower bound is eleven. The minimum is open.
\fourplate
\guide{Technical companion, \S\S2 and 13. The table counts each triple once if it works anywhere below fairness. The 66 intervals are specified in the accompanying catalogue.}

\topic{THE FIRST TRIANGLE}{Sixteen bits and a very narrow window}\label{three}
For the fair coin, waiting times are stochastically ordered~\cite{Blom,RP}. Allow any bias. Through common length 15 even the weak comparison $W_p\ge1/2$ gives a total preorder. At 16 the first strict triangle appears. Its shortest description is also its complete classification.
\triangleplate

\begin{theorem}[All the triangles at sixteen]
Below fairness there is just one cyclic triple of profiles up to rotation. Each full word has six ones. In winning order the sole proper borders have (length, ones)
\[
          (4,3)\ \longrightarrow\ (6,1)\ \longrightarrow\ (5,2)\ \longrightarrow\ (4,3).
\]
There are $2\cdot2\cdot60=240$ choices of the three words. All work on the same open interval $(\alpha,\beta)$ in Figure~\ref{triex}. The only other interval is its reflection, with all bits complemented.
\end{theorem}
The endpoints are the unique ties below fairness on $A\to B$ and $B\to C$, respectively. Their algebraic degrees are $474$ and $476$. Their separation is about $2.4792\cdot10^{-14}$. At either endpoint a strict two-step path ends in a tie. Transitivity of the weak order can therefore fail even without a strict triangle.
\begin{center}
\includegraphics[width=.71\linewidth]{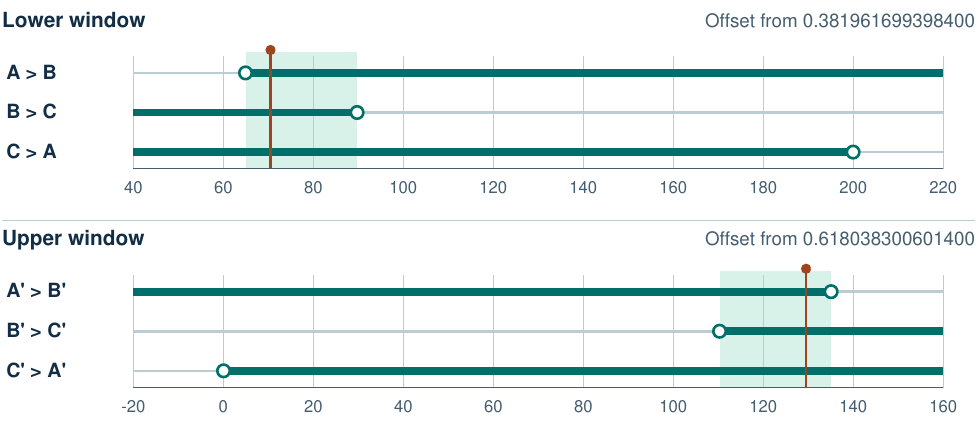}
\captionof{figure}{The two bias windows in units of $10^{-15}$. Vertical ticks mark $p_0$ and its reflection.}
\end{center}
At length 17 there are two cyclic profile triples below fairness, representing $6\,640$ word triples. At 18 there are seven, representing $113\,000$. Their windows are disjoint at each length. Length 18 is the first to allow a second proper border in a triangle. As on page~2, this extra border is a single bit shared by all three words.
\guide{Companion, \S\S3--5 and Appendix C. The defining ties specify the endpoints exactly.}

\topic{FOUR AND FIVE PLAYERS}{Two more players, twelve more bits}\label{more}
\lead{Sharp thresholds}
For four and five profiles the $6m-2$ bound holds for arbitrary compositions and borders. The minima are 22 and 28. The longest border gains two zeros, the shortest gains a single 1, and each border has to fit twice.
\newcommand{\eqfourrow}[4]{%
  \node[role] at (7,#1) {$#2$};
  \begin{scope}[shift={(15,#1)},x=\bitstep,y=1mm]
    \fill[edgepale] (-.04,-2.55) rectangle (#4,2.55);
    \fill[edgepale] ({22-#4},-2.55) rectangle (22.04,2.55);
    \draw[accent,line width=.45pt] (0,-2.55)--(#4,-2.55) ({22-#4},-2.55)--(22,-2.55);
    \node[anchor=west,font=\ttfamily\fontsize{13}{14}\selectfont] at (0,0) {#3};
  \end{scope}
  \node[font=\small] at (87,#1) {$#4$};}
\par\smallskip\noindent
\refstepcounter{figure}\label{eqfourbox}%
\settowidth{\bitstep}{\ttfamily\fontsize{13}{14}\selectfont 0}%
\makebox[\linewidth][c]{\begin{tikzpicture}[racechart]
 \framehead{76}{The smallest equal-length four-cycle}{22 bits per word}
 \node[racelabel,anchor=west] at (4,-13.4) {Word};
 \node[racelabel,anchor=west] at (15,-13.4) {Matching ends shaded};
 \node[racelabel] at (87,-13.4) {Border length};
 \draw[lightline] (4,-16.5)--(98,-16.5);
 \eqfourrow{-21.1}{A}{0111100000000000001111}{5}
 \eqfourrow{-28.4}{B}{0000000111111100000001}{8}
 \eqfourrow{-35.7}{C}{0000011000011110000011}{7}
 \eqfourrow{-43.0}{D}{0001110000000011000111}{6}
 \draw[lightline] (102,-12)--(102,-46);
 \node[racevertex] (A) at (111,-27.8) {$A$};
 \node[racevertex] (B) at (130,-15.6) {$B$};
 \node[racevertex] (C) at (130,-38.2) {$C$};
 \node[racevertex] (D) at (149,-27.8) {$D$};
 \draw[racearrow] (A)--(B);
 \draw[racearrow] (B)--(C);
 \draw[racearrow] (C)--(D);
 \draw[racearrow] (D) .. controls (146,-52) and (114,-52) .. (A);
 \draw[racearrow,draw=rust,dashed,line width=.76pt] (C)--(A);
 \draw[racearrow,draw=rust,dashed,line width=.76pt] (D)--(B);
 \draw[lightline] (4,-48.6)--(157,-48.6);
 \node[anchor=west,font=\small] at (4,-53.4) {The solid arrows give $A\to B\to C\to D\to A$ precisely for $p_-<p<p_+$.};
 \node[anchor=west,font=\small] at (4,-59.7) {$p_-=0.38196591943844349\mathbf{48179783}\ldots$};
 \node[anchor=west,font=\small] at (84,-59.7) {$p_+=0.38196591943844349\mathbf{54724560}\ldots$};
 \node[anchor=west,font=\small] at (4,-65.9) {Take $p_{\square}=1\,775\,109\,167/4\,647\,297\,250$. At this bias the dashed arrows complete two};
 \node[anchor=west,font=\small] at (4,-71.8) {triangles, $A\to B\to C\to A$ and $B\to C\to D\to B$. They share the win $B\to C$.};
\end{tikzpicture}}\par\smallskip

\newcommand{\fiverow}[4]{%
  \node[role] at (7,#1) {$#2$};
  \begin{scope}[shift={(14,#1)},x=\bitstep,y=1mm]
   \fill[edgepale] (0,-2.65) rectangle (#4,2.65);
   \fill[edgepale] ({28-#4},-2.65) rectangle (28,2.65);
   \draw[accent,line width=.45pt] (0,-2.65)--(#4,-2.65) ({28-#4},-2.65)--(28,-2.65);
   \node[anchor=west,font=\ttfamily\fontsize{12}{13}\selectfont] at (0,0) {#3};
  \end{scope}
  \node[font=\small] at (88,#1) {$#4$};}
\par\smallskip\noindent\refstepcounter{figure}\label{eqfivebox}%
\settowidth{\bitstep}{\ttfamily\fontsize{12}{13}\selectfont 0}%
\makebox[\linewidth][c]{\begin{tikzpicture}[racechart]
 \framehead{82}{The smallest equal-length five-cycle}{28 bits per word}
 \node[racelabel,anchor=west] at (4,-13.4) {Word};
 \node[racelabel,anchor=west] at (14,-13.4) {Matching ends shaded};
 \node[racelabel] at (88,-13.4) {Border length};
 \draw[lightline] (4,-16.5)--(100,-16.5);
 \fiverow{-21.2}{A}{0111110000000000000000011111}{6}
 \fiverow{-28.6}{B}{0000000001111111110000000001}{10}
 \fiverow{-36.0}{C}{0000000110000111111000000011}{9}
 \fiverow{-43.4}{D}{0000011100000000111100000111}{8}
 \fiverow{-50.8}{E}{0001111000000000000110001111}{7}
 \draw[lightline] (103,-12)--(103,-54);
 \node[racevertex] (A) at (120,-17) {$A$};
 \node[racevertex] (B) at (141,-17) {$B$};
 \node[racevertex] (C) at (150,-36) {$C$};
 \node[racevertex] (D) at (130.5,-50) {$D$};
 \node[racevertex] (E) at (111,-36) {$E$};
 \foreach \s/\t in {A/B,B/C,C/D,D/E,E/A} \draw[racearrow] (\s)--(\t);
 \foreach \s/\t in {C/A,D/A,D/B,E/B,C/E} \draw[racearrow,draw=rust,dashed,line width=.7pt] (\s)--(\t);
 \draw[lightline] (4,-56)--(157,-56);
 \node[anchor=west,font=\small] at (4,-60.6) {The solid arrows give $A\to B\to C\to D\to E\to A$ exactly for $\eta_-<p<\eta_+$.};
 \node[anchor=west,font=\footnotesize] at (4,-66.2) {$\eta_-=0.381966009295727274198\mathbf{432891272}\ldots$};
 \node[anchor=west,font=\footnotesize] at (82,-66.2) {$\eta_+=0.381966009295727274198\mathbf{444915757}\ldots$};
 \node[anchor=west,font=\small] at (4,-72.1) {At $p=283\,097\,215\,329/741\,158\,135\,644$ the dashed arrows show the other five wins.};
 \node[anchor=west,font=\small] at (4,-77.6) {Only $B\to C$ breaks the order $C,D,E,A,B$. The three triangles share this one edge.};
\end{tikzpicture}}\par\smallskip

\noindent The five-cycle occupies a window only $1.20245\cdot10^{-23}$ wide. The tie $A$ versus $B$ fixes its lower endpoint. The tie $B$ versus $C$ fixes its upper endpoint. Even rounding the witness to twenty decimal places loses the cycle.

\lead{Why six can be easier than five}
Follow the three words of Figure~\ref{triex} by their reversals in the same order. Six different words now cycle on just three profiles. In fact the possible cycle sizes with distinct words are exactly $3,6$ at lengths 16 and 17, and $3,6,9,\ldots,36$ at length 18. For six \emph{distinct profiles} the minimum is 32.
\guide{Companion, \S\S18--20, Appendices A--C and the five-edge calculation in Appendix M. In the four- and five-cycles the dashed arrows are evaluated at the indicated rational bias.}

\clearpage
\markboth{}{SIX PROFILES}
\pdfbookmark[2]{The first six-profile cycle}{firstsix}
\section*{\color{ink}How a second border saves two bits}
\begin{theorem}[Six profiles]\label{sixthm}
A strict cycle on six distinct profiles exists at common length $n$ exactly when $n\ge32$. Thus $N_6=32$. Below fairness there is just one such cyclic order up to rotation at 32 bits. At 33 bits there are two.
\end{theorem}
\newcommand{\sixrow}[5]{%
 \node[role] at (6.7,#1) {$#2$};
 \begin{scope}[shift={(13,#1)},x=\bitstep,y=1mm]
  \fill[edgepale] (0,-2.65) rectangle (#5,2.65);
  \fill[edgepale] ({32-#5},-2.65) rectangle (32,2.65);
  \fill[rust!18] (0,-2.65) rectangle (#4,2.65);
  \fill[rust!18] ({32-#4},-2.65) rectangle (32,2.65);
  \draw[rust,line width=.54pt] (0,-2.65)--(#4,-2.65) ({32-#4},-2.65)--(32,-2.65);
  \node[anchor=west,font=\ttfamily\fontsize{11.9}{12}\selectfont] at (0,0) {#3};
 \end{scope}
 \node[font=\small,text=rust] at (91,#1) {#4};
 \node[font=\small,text=accent] at (103,#1) {#5};}
\par\smallskip\noindent\refstepcounter{figure}\label{sixbox}%
\settowidth{\bitstep}{\ttfamily\fontsize{11.9}{12}\selectfont 0}%
\makebox[\linewidth][c]{\begin{tikzpicture}[racechart]
 \framehead{87}{The smallest cycle on six distinct profiles}{32 bits per word}
 \node[racelabel,anchor=west] at (4,-14) {Word};
 \node[racelabel,anchor=west] at (25,-14) {20 zeros and 12 ones};
 \node[racelabel,text=rust] at (91,-14) {Short};
 \node[racelabel,text=accent] at (103,-14) {Long};
 \draw[lightline] (4,-17)--(109,-17);
 \sixrow{-21.5}{A}{01100110110000000000000110011011}{3}{10}
 \sixrow{-28.5}{B}{00010000100011111110001000010001}{4}{13}
 \sixrow{-35.5}{C}{00010011000100001111000100110001}{4}{12}
 \sixrow{-42.5}{D}{01100000001100001111011000000011}{3}{12}
 \sixrow{-49.5}{E}{00011110001000000001100011110001}{4}{11}
 \sixrow{-56.5}{F}{01100001011000000001101100001011}{3}{11}
 \draw[lightline] (111,-12)--(111,-60);
 \node[racevertex] (A) at (124,-17.8) {$A$};
 \node[racevertex] (B) at (145,-17.8) {$B$};
 \node[racevertex] (C) at (155,-36) {$C$};
 \node[racevertex] (D) at (145,-54.2) {$D$};
 \node[racevertex] (E) at (124,-54.2) {$E$};
 \node[racevertex] (F) at (114.7,-36) {$F$};
 \foreach \s/\t in {A/B,B/C,C/D,D/E,E/F,F/A} \draw[racearrow] (\s)--(\t);
 \node[font=\small,text=accent] at (134.9,-33.5) {each beats};
 \node[font=\small,text=accent] at (134.9,-38.4) {the next};
 \draw[lightline] (4,-61.5)--(157,-61.5);
 \node[anchor=west,font=\small] at (4,-66.7) {All six arrows hold at $p=320\,681\,176\,455\,563/839\,554\,219\,752\,357$.};
 \node[anchor=west,font=\small] at (4,-73.7) {$A\to B$ opens the interval at};\node[anchor=west,font=\small] at (58,-73.7) {$0.381966011141191344255333560\mathbf{304953687}\ldots$};
 \node[anchor=west,font=\small] at (4,-80.5) {$B\to C$ closes it at};\node[anchor=west,font=\small] at (58,-80.5) {$0.381966011141191344255333560\mathbf{311099783}\ldots$};
\end{tikzpicture}}\par
\lead{Four lengths suffice}
Each shaded end contains a shorter match in orange. The short border is \textcolor{rust}{$\w{011}$} or \textcolor{rust}{$\w{0001}$}. The longer border has length $b$ and $16-b$ ones. Thus $C,D$ can both use length 12, and $E,F$ can both use length 11. The two copies in $A$ require twelve ones, those in $B$ twenty zeros. Both demands fit exactly.

At the coin $p=q^2$, each short border has probability $q^5$ and each long one $q^{16}$. All six mean waits coincide. A slight decrease in $p$ separates the races. The winning interval is only $6.15\cdot10^{-30}$ wide. Its narrowest win at the displayed fraction is $B\to C$, by $3.40\cdot10^{-36}$ above half.

\lead{A family with two borders}
Allow four more zeros to fit the long border $(14,2)$, then two more ones to fit $(9,7)$. This gives seven profiles at 36 bits and eight at 38. Starting at eight and nine, grow each parity separately. Increasing the long border weight (length plus one-count) by two adds two profiles at a cost of six bits, with the bias retuned. Thus
\[
 N_7\le36,\qquad N_m\le
 \begin{cases}3m+14 & m\ge8\text{ even},\\3m+13 & m\ge9\text{ odd}.\end{cases}
\]
\lead{Counting cycles}
Count a directed list of different profiles once up to rotation if it works at any $p<1/2$. Complementation accounts for the other half. A dash means zero.
\begin{center}\small
\begin{tabular*}{.96\linewidth}{@{\extracolsep{\fill}}lrrrrrrrr@{}}
\toprule
Word length &16&18&22&28&30&31&32&33\\\midrule
Three profiles &1&7&73&773&1\,457&1\,893&2\,620&3\,346\\
Four &--&--&1&68&175&252&426&600\\
Five &--&--&--&1&8&14&39&64\\
Six &--&--&--&--&--&--&{\color{rust}\textbf{1}}&2\\\bottomrule
\end{tabular*}
\end{center}
\guide{Companion, Appendices N--P. At 32 bits the unique order represents $571\,536\,000\,000$ word cycles up to rotation, or $8\,930\,250\,000$ classes if each word may also be reversed.}

\topic{CERTIFYING ABSENCE}{How to search without sampling the coin}\label{method}
A billion equally spaced biases could miss all four examples. How can we exclude a whole interval?

\lead{The opponent test}
Set $F(U,V)=2W_p(U,V)-1$. Suppose $U\to V\to X\to U$. Against the same tester $Z$, the difference $F(Z,V)-F(Z,U)$ is positive with $Z=U$ and negative with $Z=X$. For common length $n$, subtract the generating functions in Section~2 and average the resulting difference of survival probabilities against $Z$. With $f_Z(t)=\Pp(T_Z=t)$ and $\pi$ the law of the sum of two independent waits for $U,V$, one obtains
\[
 F(Z,V)-F(Z,U)=\sum_{j=1}^n(h_{V,j}-h_{U,j})G_j,\qquad
 G_j=\sum_{t\ge2n}\pi(t)\bigl(f_Z(t-j)+f_Z(t-j+1)\bigr).
\]
The weights are positive and nondecreasing in $j$. Indeed, deleting the first toss from a stream with first hit at time $s+1$ leaves a first hit at $s$ for $s\ge n$. Common borders cancel in the differences but continue to influence the weights.

\lead{Where a change of sign is possible}
The weights vary slowly. A pair that can reverse must have almost equal means after a small correction for border lengths. This is the quantitative form of Bansal's idea~\cite{AB}. For equal compositions let $b$ be the last differing border length. Comparing all weights with $G_b$ instead of $G_n$ charges each earlier discrepancy only for its distance from $b$. The error is controlled by
\[
          \sum_{j<b}(b-j)\,|h_{U,j}-h_{V,j}| .
\]
The largest discrepancy can be at $b$ itself, where the charge is zero. This change of reference makes the length-27 calculation practical.

\lead{A pentagon leaves a trace}
Perturb the bias slightly to settle all ties while preserving the wins. Each diagonal of a four-cycle closes a triangle. A pentagon contains a four-cycle, either by a shortcut or, if all two-step chords point backwards, by $0\to3\to1\to4\to0$ in cyclic numbering. The fifth vertex beats some of the four and loses to others. It must therefore see one of the two triangles both ways. This makes a third triangle. The three must span five vertices and their bias intervals must overlap.

\statement{Excluding five profiles}{At length 27 the $2^{27}$ words give $8\,128$ profiles. Of the $167\,580$ intervals in the reference run, $118\,016$ survive the first shared-edge test. Two refinements leave $2\,379+74$ intervals. No three have the required incidence at a common bias.}
Two prefix automata~\cite{KMP,FK} give rational scores. We certify signs by lag differences or by fraction-free elimination~\cite{Bareiss} and Descartes subdivision~\cite{MRR}. Inconclusive intervals are kept.
\lead{The mixed-composition test}
Through 33 bits every equal-length cycle uses a single one-count. At lengths 19--33 we kept even isolated triangles. We excluded all $153\,223$ mixed intervals, one by an exact polynomial test. The earlier lists settle shorter lengths. A chain of triangles sharing edges carries the common count round any cycle.
\lead{The jump to 36}
Through length 21 any cycle visits just three profiles (Section~\ref{geometry}). They recur in cyclic order. With multiplicities $a,b,c$ the possible sizes are exactly $3j$ for $1\le j\le\min(a,b,c)$. The largest values of this minimum at lengths 16, 17 and 18 are $2,2,12$, respectively. The last comes from $(20,12,224)$ at $p=17\,488\,749\,629/45\,786\,262\,997$.
\guide{Companion, \S\S3--5, 10, 18--19 and Appendices A, C, M--O. The equal-length supplement treats $n<16$.}

\clearpage\markboth{}{RIGIDITY}\section[The 6m-2 theorem]{\color{ink}The $\boldsymbol{6m-2}$ theorem}\label{geometry}
Why does the progression $16,22,28$ look so regular? In each of the three pictures the words have the same composition. Remove the entries shared by \emph{all} their profiles, including the full entry. One border remains per player. Plot this border by its counts $(x,y)$ of zeros and ones. Here $x+y$ is the border length.

\begin{center}
\begin{tikzpicture}[x=6.5mm,y=5.2mm,>=Stealth]
 \foreach \x in {0,...,9}{
  \draw[lightline!70,very thin] (\x,0)--(\x,5.2);
  \node[below,font=\scriptsize,text=coolgrey] at (\x,0){\x};}
 \foreach \y in {1,...,5}{
  \draw[lightline!70,very thin] (0,\y)--(9.3,\y);
  \node[left,font=\scriptsize,text=coolgrey] at (0,\y){\y};}
 \draw[->,ink] (0,0)--(9.8,0) node[right,font=\footnotesize]{zeros};
 \draw[->,ink] (0,0)--(0,5.85) node[right,font=\footnotesize]{ones};
 \foreach \m/\co in {3/accent,4/rust,5/ink}{
  \draw[\co,thick] (1,\m)--({2*\m-1},1);
  \foreach \i in {1,...,\m}{\fill[\co] ({2*\i-1},{\m+1-\i}) circle(1.05mm);}}
 \node[anchor=west,font=\small\bfseries,text=ink] at (12,5){One more player};
 \node[anchor=west,font=\small,text=ink] at (12,3.85){Two more zeros at one end,};
 \node[anchor=west,font=\small,text=ink] at (12,3){one extra 1 at the other.};
 \node[anchor=west,font=\small,text=accent] at (12,1.6){Two copies of each border};
 \node[anchor=west,font=\small,text=accent] at (12,.75){cost six extra bits.};
\end{tikzpicture}
\captionof{figure}{From bottom to top, the borders for three, four and five players. At $p=q^2$ the borders on a given line are equiprobable. The witnesses lie just below this bias.}
\end{center}
\begin{theorem}[Rigidity and sharp packing]\label{packing}
Suppose a cycle of words of length $n$ visits $m\ge3$ distinct profiles, all with the same composition. If each profile retains at most one entry after the common entries are removed, then $n\ge6m-2$. At equality, up to exchanging the bits, the full counts are $(4m-2,2m)$ and the only proper borders have counts
\[
                     (1+2i,m-i),\qquad 0\le i<m .
\]
For every $n\ge16$ the maximum in this class is $\lfloor(n+2)/6\rfloor$.
\end{theorem}
\lead{An integer too small to be nonzero}
Reflect to $p<1/2$. On a triangle an empty list precludes reversal. As border length increases, the reciprocal $H=q^{-x}p^{-y}$ must decrease by the opponent test. Hence each step is $(v,-u)$ with $0<u<v$. More is true. The quantitative test gives
\[
       -0.51/n < e=v\log(1/q)-u\log(1/p)<0 .
\]
Eliminate $\log(1/q)$ between two steps. Since both errors have the same sign and $v_i\le n$,
\[
 |v_1u_2-v_2u_1|\log(1/p)=|v_2e_1-v_1e_2|<0.51<\log 2 .
\]
The determinant is an integer, so it vanishes. A chain of triangles sharing edges carries the same line across the cycle. Indeed, take a connected family of triangles covering as many vertices as possible. An outside player must see the whole family uniformly or join it on a shared edge. If any remain outside, strong connectivity gives a win from a player below the family to one above it. That edge makes a triangle with every member, covering a larger set.

\lead{Why the line costs length}
Each step gains at least two zeros and loses at least one 1. For a single proper border the two copies are disjoint, since an overlap gives a smaller border. The extremes require $2(2m-1)$ zeros and $2m$ ones. Even with shared inner borders, the extra letters needed to contain them cover the possible overlap. Equality leaves no room for a shared proper border.

\noindent Without any assumptions on composition or borders, the largest number of profiles on a cycle is three for $16\le n\le21$ and four for $22\le n\le27$. The same argument with the census of Appendix O gives five for $28\le n\le31$ and six for $32\le n\le33$.
\guide{Companion, \S\S16 and 20. The packing proof justifies the letter count before invoking the quantitative test and proves that an edge-connected family of triangles spans the profiles.}

\topic{CONSTRUCTION}{How to reverse just one comparison}\label{construction}
Write $n=6m-2+d$ with $0\le d\le5$. The formula produces the first three minimal examples. Start at $i=0$, jump to $m-1$, then count down to 1.
\[
 c_i=0^{1+2i}1^{m-i},\qquad U_i=c_i\,0^{4(m-1-i)}1^{2i+d}\,c_i,\qquad 0\le i<m.
\]
The middle supplies exactly the missing letters. The border $c_i$ has no proper border of its own. A longer match would require the middle to equal $c_i$, impossible since the two zero-counts have opposite parity.

\lead{A nearly complete ranking}
Put $h=m-1$. We choose a coin for which the order of the players is
\[
                     U_{h-1},\,U_{h-2},\,\ldots,\,U_0,\,U_h,
\]
except that the last beats the first. That one reversal creates $2^{m-2}-1$ cycles up to rotation. Choose any nonempty subset of the interior players and visit them in order. In particular every cycle size from three to $m$ occurs at this one bias.

\lead{Why squares enter a problem about words}
Write $b_i=|c_i|$. The ratio between successive border reciprocals is $r=p/q^2$. At $r=1$ the full words have equal means, but the different positions of the borders in the waiting law still matter. Moving $p$ a little below the solution of $p=q^2$ offsets this effect. The first useful difference after cancellation involves two independent early waiting times. At lag $\ell$ the two half-credit terms count pairs of offsets in two triangles. Their sizes add to
\[
                 \frac{\ell(\ell+1)}2+\frac{\ell(\ell-1)}2=\ell^2 .
\]
For the comparisons with $U_h$, the relevant quantity becomes the average of these squares from $b_i$ through $b_h-1$. It increases with $i$. Put the threshold between the two largest averages. Only one comparison crosses it.

\begin{center}
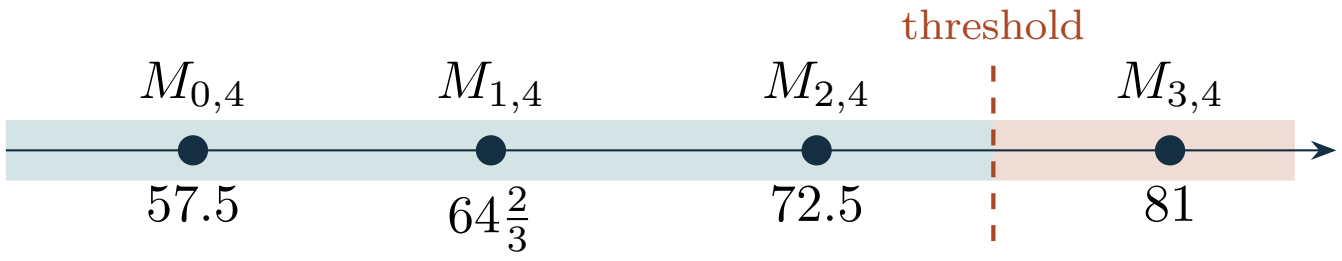

\begin{tikzpicture}[x=2.75mm,y=1mm,>=Stealth]
\draw[accent!17,line width=4mm] (53,0)--(76.75,0);
\draw[rust!19,line width=4mm] (76.75,0)--(84,0);
\draw[->,ink] (53,0)--(85,0);
\foreach \v/\i/\lab in {57.5/0/57.5,64.666667/1/{64\tfrac23},72.5/2/72.5,81/3/81}{
 \fill[ink] (\v,0) circle(1mm);
 \node[above,font=\small] at (\v,1.1) {$M_{\i,4}$};
 \node[below,font=\small] at (\v,-1.1) {$\lab$};}
\draw[rust,thick,dashed] (76.75,-6)--(76.75,6);
\node[above,text=rust,font=\scriptsize] at (76.75,6){threshold};
\end{tikzpicture}
\captionof{figure}{For five players the border lengths are $6,7,8,9,10$. The four averages explain the choice of tuning. Exact comparisons certify this finite example.}
\end{center}
The estimate is uniform for $m\ge10$. For $3\le m\le9$ the 42 choices of $(m,d)$ need only 714 comparisons at rational biases.

\lead{Prescribing the composition}
For a triangle, vary the middle runs instead. At every $n\ge16$, every one-count $6\le s\le n-10$ works at some $p<1/2$. Reflection gives every composition with at least six of each letter for $n\ge19$. For $s=\lfloor n/2\rfloor$, varying the middle without creating extra borders gives at least $2^{3n/4-O(1)}$ different triples at a single bias.
\guide{Companion, \S\S6, 14--15 and 20, Appendix B. The bias can depend on the length and composition. The archived Lean theorem uses exactly ten zeros.}

\topic{ABUNDANCE}{How many different races can one interval hold?}\label{many}
So far all our examples of a first equal-length cycle lie close to the same coin. Choose instead any open interval $I\subset(0,1)$ of positive length, however far from this coin. How many of the constructions can we move there?

\begin{theorem}[Local abundance]
For every sufficiently large $n$ some $p\in I$ admits at least $c_I n$ words of length $n$ and one composition, ordered with just the extreme edge reversed. Here $c_I>0$ is independent of $n$.

Let $B_n(I)$ count the unordered triples of profiles of common length $n$ and common composition, each with exactly one proper border, which cycle somewhere in $I$. Then
\[
                          B_n(I)=\Theta_I(n^5\log n).
\]
The same order holds after erasing common entries if one counts each full composition and each unordered triple of single remaining entries once.
\end{theorem}
The first statement produces many cycle sizes at the \emph{same} bias. The second counts families across an interval. Their individual biases may differ.

\lead{Move the centre}
Pass to a subinterval and reflect if necessary to work below fairness. Replace the step $(2,-1)$ by $(v,-u)$ with $0<u<v$. The new centre is the solution of
\[
                            p_*^u=(1-p_*)^v .
\]
Such centres are dense because $\log p/\log(1-p)$ runs continuously from infinity to one. Choose a direction whose centre is inside $I$. A line of that slope holds linearly many admissible border points. The same calculation with averages of squares reverses exactly one edge.

\lead{Count the lines that work}
Collinearity bounds the count by the number of triples on lines of an $(n+1)$-square grid, times the number of full compositions. The grid contributes order $n^4\log n$~\cite{GK}. For a primitive direction of maximum coordinate $s$, there are order $n^2$ choices of a first point and at most order $(n/s)^2$ choices of the two spacings. Summing over directions gives the logarithm.

For the lower bound, begin with a smaller square grid. Shear and stretch it so that a positive fraction of its collinear triples acquire slopes whose centres lie strictly inside $I$. Translation places both coordinates between $n/40$ and $n/10$. The middle runs then have room to spare for every zero-count from $n/3$ to $2n/3$. The lag argument works even for unevenly spaced points. This supplies the last factor of $n$. Figure~\ref{grid} shows the linear map $(i,j)\mapsto(Di,-Li-j)$ before translation.
\begin{center}
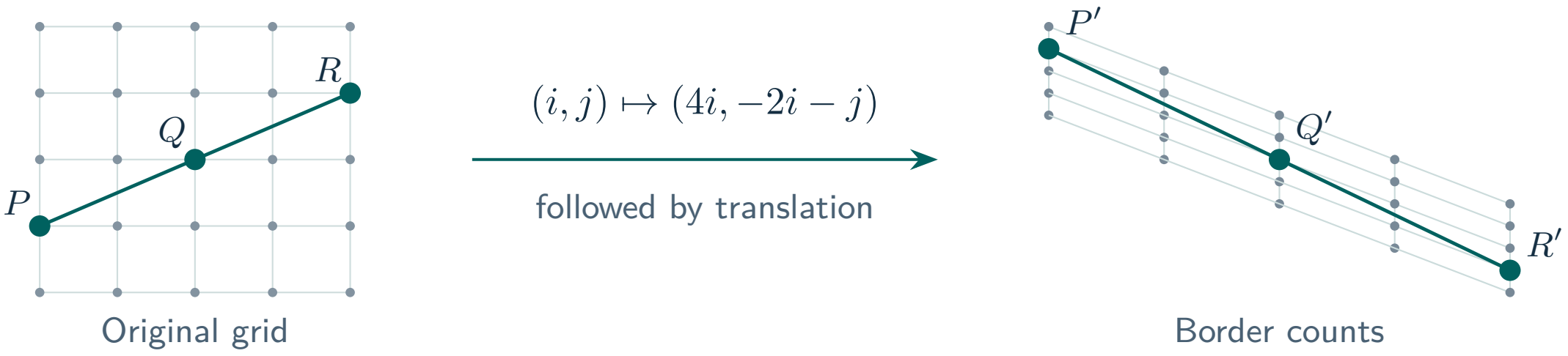

\begin{tikzpicture}[x=1mm,y=1mm,>=Stealth,inner sep=0pt]
 \begin{scope}[shift={(10,1)},x=7mm,y=6mm]
  \foreach \i in {0,...,4}{\draw[lightline!70,thin] (\i,0)--(\i,4) (0,\i)--(4,\i);}
  \foreach \i in {0,...,4}\foreach \j in {0,...,4}{\fill[coolgrey!68] (\i,\j) circle (.42mm);}
  \draw[accent,line width=.9pt] (0,1)--(4,3);
  \foreach \a/\b/\letter in {0/1/P,2/2/Q,4/3/R}{\fill[accent] (\a,\b) circle (.96mm);
  \node[anchor=south east,text=ink,font=\footnotesize] at (\a-.10,\b+.16) {$\letter$};}
  \node[anchor=north,font=\sffamily\footnotesize,text=coolgrey] at (2,-.37) {Original grid};
 \end{scope}
 \draw[-{Stealth[length=2.5mm]},accent,line width=.75pt] (49,13)--(91,13);
 \node[font=\small,text=ink] at (70,18) {$(i,j)\mapsto (4i,-2i-j)$};
 \node[font=\sffamily\footnotesize,text=coolgrey] at (70,8.5) {followed by translation};
 \begin{scope}[shift={(101,1)},x=2.6mm,y=2mm]
  \foreach \i in {0,...,4}{
    \draw[lightline!76] ({4*\i},{12-2*\i})--({4*\i},{8-2*\i}) (0,{12-\i})--(16,{4-\i});
    \foreach \j in {0,...,4}{\fill[coolgrey!74] ({4*\i},{12-2*\i-\j}) circle (.42mm);}}
  \draw[accent,line width=.9pt] (0,11)--(16,1);
  \foreach \a/\b/\letter in {0/11/P,8/6/Q,16/1/R}{\fill[accent] (\a,\b) circle (.96mm);
  \node[anchor=south west,text=ink,font=\footnotesize] at (\a+.53,\b+.6) {$\letter'$};}
  \node[anchor=north,font=\sffamily\footnotesize,text=coolgrey] at (8,-1.11) {Border counts};
 \end{scope}
\end{tikzpicture}
\captionof{figure}{With $D=4$ and $L=2$, a step $(2,1)$ becomes $(8,-5)$. Border length increases by three.}\label{grid}
\end{center}

\guide{Companion, \S\S14--17. Its grid count and uniform lag estimate justify the order of growth even on intervals close to an endpoint.}

\topic{FIXING THE COIN}{Dense sets separated by a positive measure}\label{fixed}
Could we make the rules fairer by agreeing on a common length before the race? To see what is lost, keep $p$ fixed. On $T=(0,1)$ write
\[
 \begin{aligned}
 S&=\{p:\text{some three words form a strict triangle}\},\\
 \A&=\{p:\text{some three words of the same length form a strict triangle}\},\\
 C&=\{p:\text{some three words with the same letter counts form a strict triangle}\}.
 \end{aligned}
\]
Thus $C\subseteq\A\subseteq S$. Each set is open by continuity, dense by Section~\ref{many} and symmetric by complementation. The set $S\setminus\A$ of biases that require unequal lengths has no interior. How large can it be?

\begin{theorem}[Separation]
Throughout $I=[0.4925992,0.4926085]$ we have
\[
           \w{11111}\to\w{100001}\to\w{000111}\to\w{11111}.
\]
Yet $|I\cap\A|<10^{-8}$. More than $99.8\%$ of the coins in $I$ therefore require unequal lengths. Including the reflected interval gives $|S\setminus\A|>1.858\cdot10^{-5}$.
\end{theorem}
\noindent To prove the inclusion we check just six margins. Stop a race at the first finish. Differentiating the likelihood of the stopped path bounds the curvature of $F$ by $4\E\min(T_U,T_V)/(pq)$. At the two endpoints all three margins in $F$ exceed $1.95\cdot10^{-7}$. The chord error is below $2.5\cdot10^{-8}$. To exclude equal lengths on most of $I$ takes more work. Beyond a finite search, the corrected means must be so close that we can sum the lengths of all the remaining possible windows.

\statement{Lebesgue measures}{On the full bias interval, the following bounds hold.
\[
       0.36544524< |S| <0.996348,\qquad
       7.36582\cdot10^{-14}<|\A|<0.854337 .
\]
The measures of $S,\A,C$ on every rational subinterval are computable.}
\begin{center}\includegraphics[width=.94\linewidth]{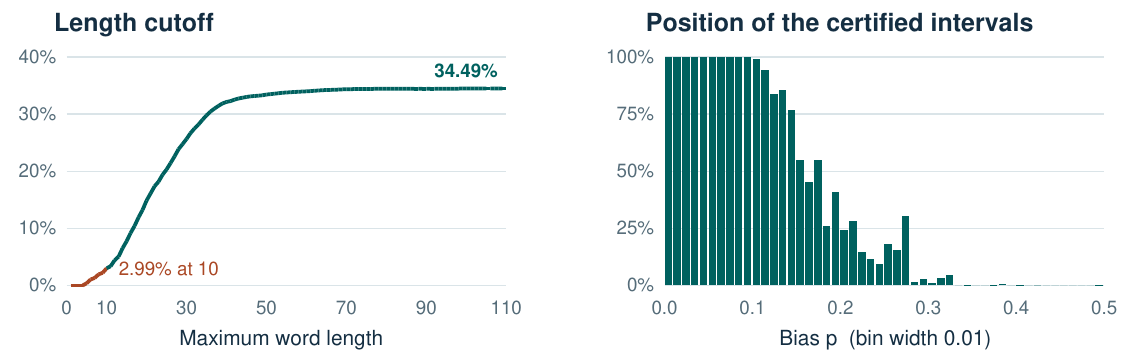}
\captionof{figure}{Left, the fraction covered as the maximum length increases, exact through ten and lower bounds thereafter. Right, a larger certified cover of part of $S$, by bias.}
\end{center}
A further restriction holds if $p\le p_\dagger$, where $p_\dagger^2=(1-p_\dagger)^3$, or if $0.447\le p\le0.450$. Every equal-length triangle there has equal letter counts. Thus $C=\A$ on both ranges and their reflections.
\guide{Companion, \S\S7, 10--11 and Appendices D--F. The upper bounds sum outer covers. The lower bounds use actual winners on intervals.}

\topic{ARITHMETIC BIASES}{Which unfair coins restore a ranking?}\label{arith}
For a positive integer $k$, let $p_k$ solve $p=(1-p)^k$. One 1 then costs precisely as much in probability as $k$ zeros. With $\lambda=1/q$, a word with $z$ zeros and $s$ ones has probability $\lambda^{-w}$, where $w=z+ks$ is its \emph{weight}.

\begin{theorem}[Arithmetic coins]
At $p_2,p_3,p_5$ the race strictly orders distinct profiles, with no restriction on length. A strict triangle exists at $p_7$ and at every $p_k$ with $k\ge15$.
\end{theorem}
The case $k=3$ is Bansal's negative answer~\cite{AB} to Question~44 of Riis and Paterson~\cite{RP}. It is worth stressing what this means. A player with the longer mean wait can beat one with a shorter mean, yet the winners of \emph{all} the races still fit into a single ranking.

\lead{From infinitely many words to finite checks}
The first correction to mean order adds a weighted average of border lengths,
\[
       R_U=\mu_U+\frac{\sum_j jh_{U,j}}{\mu_U}.
\]
Every term $h_{U,j}$ at a border is a power of $\lambda$. At $k=2$ the base is the golden ratio, satisfying $\lambda^2=\lambda+1$, and at $k=5$ it is the plastic number, satisfying $\lambda^3=\lambda+1$. In each case the remaining conjugates have modulus less than one. A nonzero difference of sums of powers has nonzero integral norm. Bounding the other factors of this norm separates the possible values at the real root. For long words the error in comparing the corrected ranks becomes smaller than the relevant separation, apart from explicitly described cancellations. The remaining short comparisons are finite.

The cancellations are real. At $p_2$ the words $\w{101}$ and $\w{0010}$ have the same corrected rank, yet the former scores $0.505445568\ldots$. A second comparison orders the words within this rank class.

\lead{The positive tail}
For $k=15,16,17$ use
\[
               \w{110}\ \to\ 0^{k+1}\ \to\ 0^4\,1\,0^{k-5}\ \to\ \w{110}.
\]
The run is competitive because its occurrences cluster. At $k=14$ the first arrow fails and at $18$ the last one fails. Other witnesses cover $18$ through $20$. The chord argument of Section~\ref{fixed}, applied to many overlapping intervals, gives
\[
             (0,0.0905365]\ \cup\ [0.0905404,0.1054198]\ \subset S .
\]
This covers $p_k$ from $21$ onwards. With four further examples it also gives $1/d\in S$ for every integer $d\ge6$. The small gap between the two intervals is a gap in the present cover.

\statement{Unresolved indices}{Among positive integers only $k=4,6,8,\ldots,14$ remain unsettled here. The fair coin is $p_1$.}
\guide{Companion, \S\S8--10 and Appendices F, I and J. The point-order arguments use finite comparisons. We have not used the proposed exclusion at $k=4$.}

\topic{THE EXCEPTION AT SEVEN}{When six tosses almost pay for a border}\label{seven}
At $p_7=0.20345564587154\ldots$, changing seven zeros into a single 1 saves six tosses without changing a word's probability. Can a self-overlap cancel almost exactly that advantage? Consider
\[
 \begin{aligned}
 A_c&=1\,0^4\,1\,0^c\,1\,0^4, & |A_c|&=11+c,\\
 B_c&=1\,0^{14+c}\,1\,0,       & |B_c|&=17+c,\\
 C_c&=1\,0^{22+c},             & |C_c|&=23+c.
 \end{aligned}
\]
All three have weight $29+c$. Write $M=\lambda^{29+c}$. Apart from the extra border at $c=4$, their means in reverse order are
\[
        \mu_C=M,\qquad \mu_B=M+\lambda^8,\qquad \mu_A=M+\lambda^{11}.
\]
The successive increases are $6.17050\ldots$ and $6.03879\ldots$. Both nearly balance the six-toss saving. The resulting contest is close enough for the next correction to decide it.

\begin{center}\small
\begin{tabular}{@{}crrrl@{}}\toprule
$c$ & $A$ against $B$ & $B$ against $C$ & $C$ against $A$ & Result\\\midrule
0 & $-0.00393$ & $+0.06809$ & $+0.03965$ & First edge fails\\
1 & $+0.00217$ & $+0.03219$ & $+0.04758$ & \textbf{Triangle}\\
2 & $+0.00431$ & $+0.00103$ & $+0.05936$ & \textbf{Triangle}\\
3 & $+0.00387$ & $-0.02584$ & $+0.07309$ & Second edge fails\\\bottomrule
\end{tabular}
\par\smallskip{\footnotesize Signed advantages $2MF$, rounded. A positive number favours the first word.}
\end{center}
\begin{center}\includegraphics[width=.76\linewidth]{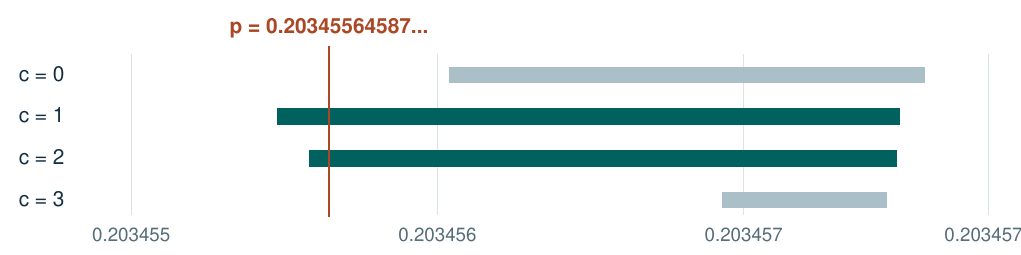}
\captionof{figure}{Four cycles on nearby intervals of biases. The vertical line at $p_7$ crosses precisely the middle two intervals.}
\end{center}
\begin{theorem}[A classification at all weights]
At $p_k$ with $k\in\{6,7,8\}$ take three words of equal weight, with one-counts $3,2,1$ respectively. Each word must begin or end with a 1. Then the only cyclic profiles occur at $k=7$. They are the profiles of $A_c\to B_c\to C_c\to A_c$ for $c=1,2$, giving $16+24=40$ unordered triples of words.
\end{theorem}

At six and eight the nearest border cost misses the saving by more than $0.45$. At seven the correction eventually becomes too small to bridge even the smaller discrepancy. The theorem leaves open whether a different arrangement at seven can also work.

\lead{The direction of the cycle}
For lengths $l,l+x,l+x+y$ and bounded proper borders, a suitable positive rescaling makes the leading rank differences telescope round the cycle. The next terms sum to $2xy/M+O(l^3/M^2)$ for fixed gaps. Thus the two short head starts together can outweigh the single long one. This predicts the orientation. The small signs in the table require exact enclosures.
\guide{Companion, \S9 and Appendix H. The proof combines 2,541 finite comparisons with a uniform estimate from weight 47 onwards.}

\topic{LOCAL GEOMETRY}{Everywhere dense, almost everywhere finite}\label{local}
\begingroup\fontsize{10.6}{12.65}\selectfont\setlength{\parskip}{1.5pt}\setlength{\abovedisplayskip}{5pt}\setlength{\belowdisplayskip}{5pt}
Does a typical coin admit cycles of every size? Topology and measure give different answers.

\begin{theorem}[Recurrence]
A dense $G_\delta$ set of biases admits cycles of every size at least three, each at infinitely many common lengths and with a common composition. Yet the larger set of biases admitting triangles of unbounded maximum length has Hausdorff dimension zero. Almost every coin admits only finitely many triangles.
\end{theorem}

\noindent For each cycle size, the union of winning intervals beyond any length cutoff is open and dense by Section~\ref{many}. Intersect over sizes and cutoffs. On any compact subinterval of $T$, periodicity and near equality of means confine the biases for triangles of maximum length $N$ to $\exp(O((1+\log N)^2))$ intervals of length $e^{-cN}$. Their $s$th powers are summable for every $s>0$.

\lead{The complement}
The triangle-free set $D=T\setminus S$ contains a perfect set $K$ of measure $|K|=|D|>0.003652$. No rational member of $D$ is isolated. Outside a set of Hausdorff dimension zero, each $x\in D$ satisfies $|S\cap(x-r,x+r)|=o(r^j)$ for every $j>0$.

\lead{Three exceptional points}
Mike Paterson asked what happens near Bansal's coin. How much of a small interval next to it admits a triangle? The fraction tends to zero, yet the measure eventually exceeds every fixed multiple of $r^2$.

\begin{localmeasure}
Fix $x=p_2,p_3$ or $p_5$. Take $I_r=(x-r,x)$ or $(x,x+r)$. Put $L=\log(1/r)$ and $\Lambda=\log L$ with natural logarithms. On either side,
\[
 D_x(r):=\frac{\log(|S\cap I_r|/r^2)}{\Lambda^2}
   =\frac{1}{\log 2}-\frac{2}{\log 2}\frac{\log\Lambda}{\Lambda}
      +O\!\left(\frac1\Lambda\right).
\]
The least possible length of the longest word in a triangle anywhere in $I_r$ is
$L_x(I_r)=L/\log(1/x)+O(\Lambda)$.
\end{localmeasure}
\noindent All six quotients eventually approach $1/\log 2$ from below. How small must $r$ be?\par
\begingroup
\setlength{\parskip}{2pt}
\setlength{\fboxsep}{7pt}\setlength{\fboxrule}{.55pt}
\noindent\fcolorbox{accent}{tint}{\begin{minipage}{\dimexpr\linewidth-2\fboxsep-2\fboxrule\relax}
\small
{\color{ink}\bfseries Nine examples near three exceptional coins}\hfill
{\color{accent}\bfseries $1/\log 2\approx 1.4427$}\par
For each $I_r$ we certify a list of winning intervals. The smallest maximum word length in that list is $n$, so $L_x(I_r)\le n$. If the union has length $w$, we report the fraction $w/r$ covered and the lower bound $d=\log(w/r^2)/\Lambda^2\le D_x(r)$, both rounded down.\par
\smallskip
{\renewcommand{\arraystretch}{1.04}\setlength{\tabcolsep}{2.7pt}
\begin{tabular*}{\linewidth}{@{\extracolsep{\fill}}crrrrrrrrr@{}}
 &\multicolumn{3}{c}{\color{accent}\bfseries Left of $p_2$}
 &\multicolumn{3}{c}{\color{accent}\bfseries Left of $p_3$}
 &\multicolumn{3}{c}{\color{accent}\bfseries Right of $p_5$}\\
\cmidrule(lr){2-4}\cmidrule(lr){5-7}\cmidrule(l){8-10}
$r$ & $n$ & Covered & $d$ & $n$ & Covered & $d$ & $n$ & Covered & $d$\\
$10^{-3}$ & 9 & $2.20\%$ & $0.828$ & 10 & $8.37\%$ & $1.185$ & 15 & $4.23\%$ & $1.002$\\
$10^{-4}$ & 11 & $1.63\%$ & $1.033$ & 13 & $7.48\%$ & $1.342$ & 17 & $16.36\%$ & $1.501$\\
$10^{-5}$ & 15 & $2.17\%$ & $1.287$ & 17 & $1.65\%$ & $1.241$ & 17 & $\mathbf{46.45\%}$ & $\mathbf{1.799}$\\
\end{tabular*}}\par\smallskip
\textbf{\color{ink}Reading the last entry.} At $p=0.245129$ these words of lengths $13,17,9$ form a cycle.
\par\smallskip\centerline{$ \w{0000101000010}\to\w{00010000000000010}\to\w{011000011}\to\w{0000101000010}.$}\smallskip
The catalogue on page~3 excludes lengths up to ten here. Hence $11\le L_{p_5}(I_r)\le17$, compared with a leading term of $8.19$. The union of the 36 windows gives $4.645\cdot10^{-6}<|S\cap I_r|\le10^{-5}$. Thus $1.799<D_{p_5}(10^{-5})<1.929$, above the limit.
\end{minipage}}
\endgroup

\lead{Where the two terms come from}
In $U0^i1^jU$ we choose both the weight and the length of the border $U$. Varying length at fixed weight keeps the probability at $x$ but changes its derivative, moving the winning interval. Counting only weights loses half the leading constant.

If each layer is just over twice the size of the last, about $\Lambda/\log 2$ layers fit. Our construction uses a fraction of order $1/\Lambda$ of each range, costing $2\log\Lambda$ per layer. Conversely, two words locate a possible interval. When a gap nearly halves, the new border weight and the length difference must both lie near their midpoints. This imposes the same cost.
\guide{Companion, Appendices D and I--L. Only the upper measure estimate needs the order theorem and localisation. The examples are certified by \texttt{checks/local-table.py}.}
\endgroup\clearpage\markboth{}{LOCAL GEOMETRY}
\phantomsection\pdfbookmark[2]{A crossing near the plastic coin}{crossing-examples}
\section*{\color{ink}A crossing near the plastic coin}
\noindent On the right of $p_5$ the quotient is still \emph{above} its limit at $r=10^{-10}$. Yet it must fall below the limit at some smaller radius.

\par\smallskip\begingroup
\setlength{\fboxsep}{7pt}\setlength{\fboxrule}{.55pt}
\noindent\fcolorbox{accent}{tint}{\begin{minipage}{\dimexpr\linewidth-2\fboxsep-2\fboxrule\relax}
\small\setlength{\parskip}{2pt}
{\bfseries\color{ink}Eighteen one-sided tests}\hfill{\bfseries\color{accent}$1/\log 2=1.442695\ldots$}\par
Each entry comes from a union of winning intervals of total length $w$. As on page~14, $n$ is an upper bound on the shortest maximum length and $d=\log(w/r^2)/\Lambda^2$ is a lower bound on $D_x(r)$. Here coverage $w/r$ is a fraction. Both numerical columns round down.
\par\smallskip
{\renewcommand{\arraystretch}{1.1}\setlength{\tabcolsep}{2pt}
\begin{tabular*}{\linewidth}{@{\extracolsep{\fill}}lrrrrrrr@{}}
\toprule
&&\multicolumn{3}{c}{\bfseries\color{accent}Left of $x$}&\multicolumn{3}{c}{\bfseries\color{accent}Right of $x$}\\
\cmidrule(lr){3-5}\cmidrule(l){6-8}
$x$&$r$&$n$&$w/r$&$d$&$n$&$w/r$&$d$\\
\midrule
\rowsinput fine-table.tex 
\bottomrule
\end{tabular*}}
\end{minipage}}
\endgroup

\lead{Reading the highlighted entry}
The 680 disjoint intervals on the right of $p_5$ at $r=10^{-10}$ have total length $w>1.485\cdot10^{-14}$. They cover just over $0.01485\%$ of that neighbourhood. Even this fraction gives
\[
 D_{p_5}(10^{-10})\ \ge\ \frac{\log(w/10^{-20})}{(\log\log 10^{10})^2}
      >1.4444>1/\log 2 .
\]
Since the measure varies continuously with $r$, the theorem forces a crossing. Its location and uniqueness are unknown.

\par\smallskip\begingroup
\setlength{\fboxsep}{7pt}\setlength{\fboxrule}{.55pt}
\noindent\fcolorbox{accent}{white}{\begin{minipage}{\dimexpr\linewidth-2\fboxsep-2\fboxrule\relax}
\small\setlength{\parskip}{2pt}
{\bfseries\color{ink}A triangle within $10^{-20}$ of $p_5$}\hfill {\bfseries\color{accent}$A\to B\to C\to A$}\par
Take the exact decimal $p=0.24512233375330723995879406265968331$. It lies about $8.30\cdot10^{-21}$ to the right of $p_5$. Dots join runs of bits. Exponents count repetitions. The margin is $W_p-1/2$.
\par\smallskip
{\renewcommand{\arraystretch}{1.15}
\begin{tabular*}{\linewidth}{@{\extracolsep{\fill}}clrlr@{}}
\toprule
&Word&Length&Win&Margin greater than\\
\midrule
$A$&$1\cdot 0^3\cdot 1\cdot 0\cdot 1^{25}\cdot 0^3\cdot 1$&35&$A\to B$&$3.688\cdot10^{-36}$\\
$B$&$0^9\cdot 1^{26}\cdot 0^8$&43&$B\to C$&$7.941\cdot10^{-37}$\\
$C$&$0\cdot 1^2\cdot 0^{19}\cdot 1^{21}\cdot 0\cdot 1^2\cdot 0$&47&$C\to A$&$1.546\cdot10^{-35}$\\
\bottomrule
\end{tabular*}}\par\smallskip
All three wins persist on an interval of width greater than $2.214\cdot10^{-36}$ containing $p$. This triple gives the last entry $n=47$. It need not be the shortest possible.
\end{minipage}}
\endgroup

\lead{Why the other entries do not settle the sign}
Each cell uses at most 680 intervals. A smaller lower bound can simply mean that the search captures less of the full set. Even going from $10^{-10}$ to $10^{-20}$ moves $\Lambda$ only from $3.14$ to $3.83$. The first correction term is still about one. These finite bounds cannot rank the six rates of convergence.
\guide{Companion, \S\S L.8--L.10. The folder \texttt{small-radii/} gives all 12,234 interval certificates and the program for checking the displayed triangle.}

\topic{NEAR A DETERMINISTIC COIN}{Why the even lengths seem to win}\label{ends}
Let $S_N$ be the biases admitting a triangle with longest word of length at most $N$. Put $c_N=|S_N|$ and $g_N=c_N-c_{N-1}$. Thus $g_N$ measures the new biases gained at the $N$th step. Near zero, put $L(p)=\min\{N:p\in S_N\}$.

\begin{center}\includegraphics[width=.97\linewidth]{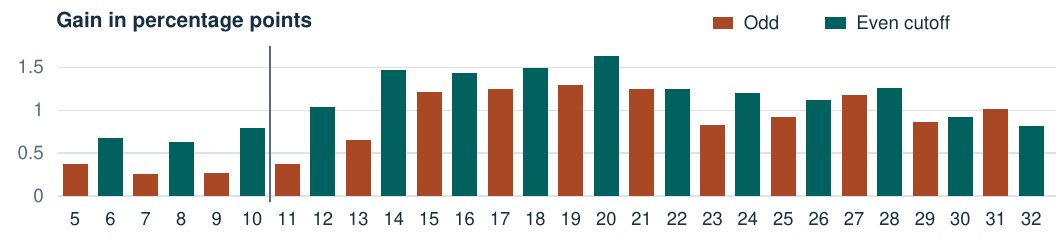}
\captionof{figure}{Early gains in percentage points. Beyond the vertical line these are differences of lower bounds. Such a difference need not bound the actual gain.}
\end{center}
\begin{theorem}[The ends of the interval]
Let
\[
 b=\frac{51+\sqrt{193}}{70},\qquad
 \tau_0=\frac1{(1-b)(8b-4)}=4.01172847\ldots .
\]
Then
\[
 L(p)=\sqrt{\tau_0/p}+O(1)\quad(p\downarrow0),\qquad
 |S|-c_N=\frac{2\tau_0}{N^2}+O(N^{-3}).
\]
Both $g_{2j}>g_{2j-1}$ and $g_{2j}<g_{2j-1}$ occur on sets of indices $j$ of positive lower density.
\end{theorem}
\lead{Where the square root comes from}
When $p$ is sufficiently small each word in a shortest triple contains just one 1. In $0^a1\,0^b$ the proper borders are exactly the zero runs up to length $\min(a,b)$. The first correction to the dominant common waiting time is governed by integers. The next has size $pN^2$. It takes a correction of order one to overcome an integer step. That is why the word length grows like $1/\sqrt p$, even though the wait for one 1 grows like $1/p$.

\lead{Why the early pattern changes}
After division by the longest length the three optimal lengths approach $4/5,b,1$. The optimum balances the two constraints $(b-4/5)(6b+32/5-10)=(1-b)(8b-4)$. Rounding the first creates a period of five. Rounding the second samples an irrational rotation. Both effects survive in the difference of consecutive gains, so neither parity keeps the lead.

\lead{If lengths must agree}
Single-1 words at one length have nested border lists and cannot cycle. In fact, fix $0<\alpha<2/3$. Outside a subset of $[x,2x]$ of measure $o(x)$ as $x\downarrow0$, any equal-length triangle must have exactly two ones in each word and common length
\[
                   x^{-\alpha}< n <10\log(1/x)/x .
\]
This restricts any possible witness. Existence for every sufficiently small bias remains open.
\guide{Companion, \S12 and Appendices E and G. The parity theorem uses the next-order term in the cutoff. The leading $N^{-2}$ tail alone cannot decide the sign.}

\topic{OPEN PROBLEMS}{Seven questions about one coin}
\ask{1. Is seven the only early exception?}
The pattern suggested by the arithmetic coins is
\[
             p_k\in S \quad\Longleftrightarrow\quad k=7\ \text{or}\ k\ge15 .
\]
The right-to-left implication is proved. The finite evidence for the other direction is summarised below. At $k=7$ can any profiles beyond the two of Section~\ref{seven} work?
\begin{center}\small
\begin{tabular}{@{}lrrrrrrrrrr@{}}\toprule
$k$&4&6&7&8&9&10&11&12&13&14\\
Maximum weight checked&46&58&64&69&74&79&84&89&93&98\\
Cyclic profile triples&0&0&2&0&0&0&0&0&0&0\\\bottomrule
\end{tabular}
\end{center}
\ask{2. Can one name a bias requiring unequal lengths?}
Section~\ref{fixed} proves that uncountably many such biases exist. Does $p=1/16$ work? The unrestricted triangle
\[
       \w{0011000}\ \to\ 0^{22}1\,0^{22}\ \to\ 0^51\,0^{41}\ \to\ \w{0011000}
\]
is known. It remains to rule out \emph{every} equal-count replacement. Another candidate is $p_7$. At any $p_k$ with $k\ge2$ an equal-length triangle would require at least two residual borders in one word. Indeed the nonzero log errors of Section~\ref{geometry} would otherwise be integer multiples of $\log(1/q)$, too large for the quantitative test.

\ask{3. How far does the first interval extend?}
Determine $\sup\{a:(0,a)\subseteq S\}$. The first gap left by the cover is $(0.0905365,0.0905404)$. Does $\A$ contain any interval $(0,\delta)$? More generally, is $\A=C$? Even a triangle of three different compositions would not settle the last question if another triple at the same bias had equal counts.

\ask{4. What is the price of a seventh profile?}
We have $34\le N_7\le36$. Can 34 or 35 bits suffice? More generally, can a third remaining border improve the coefficient three in our upper bound? Is $N_m$ even bounded below by a positive multiple of $m$?

\ask{5. Can a coin realise every tournament?}
For a given finite tournament, can we choose one coin and one word per player to reproduce every edge? Try first the regular tournament on five players, each winning twice. The five-cycle in Figure~\ref{eqfivebox} has a different score sequence.

\ask{6. How many cycles can be seen?}
How fast do the counts on page~\pageref{sixbox} grow for each fixed cycle size? Does $n^5\log n$ survive arbitrary borders for triangles? How large can the smallest of the three advantages $W_p-1/2$ be? Can it exceed $n^{-a}$ for some fixed $a$ at infinitely many common lengths?

\ask{7. Is any triangle-free coin isolated?}
Can every sufficiently small nonzero change of bias introduce a triangle? Every isolated point would be computable, and none could be rational. For a transcendental example the lengths would have to grow without bound on both sides. Otherwise a fixed pair would tie at a transcendental root of a nonzero polynomial.
\guide{Companion, \S\S16 and 21 and Appendix D. The weight cutoffs apply separately to each of the three words. They give no exclusion beyond the stated range.}

\clearpage\markboth{}{PROOFS AND SOURCES}
\section*{\color{ink}Proofs and verification}\small
\addcontentsline{toc}{section}{Proofs and verification}
The \emph{Technical companion}, the corresponding Lean~4 sources and the computational certificates are archived together~\cite{archive}. The section guides refer to that volume. See the \href{https://github.com/SR123/which-coins-admit-cyclic-races}{GitHub repository} for build instructions.

\lead{Formal proofs}
The Lean~4 development treats the waiting laws, the exclusions through length eight, the listed intervals and boundary ties at sixteen, and the existence of triangles at every common length from sixteen onwards. The new files verify all 34 pairwise wins in Figures~\ref{triex}, \ref{eqfourbox}, \ref{eqfivebox} and \ref{sixbox} at their rational witnesses, the 36-player example at length 18, the equal visit counts on three profiles, the chord tests, and two implications in the packing proof. The longer exclusions, the census, the two-border family and the analytic results use written proofs and computation.

\lead{Acknowledgements}
This paper continues joint work with Mike Paterson~\cite{RP}. His question about a neighbourhood of the cubic coin led to Section~\ref{local}. I thank Arihant Bansal for communicating his answer to Question~44 and the comparison method behind Section~\ref{method}.

\lead{Disclosure on AI Use}
I developed the arguments, computations, illustrations and exposition in interaction with OpenAI Codex, including GPT-6.3 Astra, and Anthropic Claude Fable 5.2. Both assisted with the Lean proofs and independently examined the local estimates and the second-order argument in Appendices K and L. The authors assume responsibility for all content.
\begingroup
\setlength{\parskip}{0pt}

\endgroup


\begin{thebibliography}{13}
\setlength{\itemsep}{1.65pt}\fontsize{9.8}{11.6}\selectfont
\bibitem{AB} A. Bansal. \emph{A biased coin with transitive independent pattern races}. Private communication, December 2026.
\bibitem{Bareiss} E. H. Bareiss. \doi{10.1090/S0025-5718-1968-0226829-0}{Sylvester's identity and multistep integer-preserving Gaussian elimination}. \emph{Math. Comp.} \textbf{22} (1968), 565--578.
\bibitem{Blom82} G. Blom. On the mean number of random digits until a given sequence occurs. \emph{J. Appl. Probab.} \textbf{19} (1982), 136--143.
\bibitem{BT} G. Blom and D. Thorburn. How many random digits are required until given sequences are obtained? \emph{J. Appl. Probab.} \textbf{19} (1982), 518--531.
\bibitem{Blom} G. Blom. \doi{10.2307/3213691}{On the stochastic ordering of waiting times for patterns in sequences of random digits}. \emph{J. Appl. Probab.} \textbf{21} (1984), 730--737.
\bibitem{FK} J. C. Fu and M. V. Koutras. \doi{10.1080/01621459.1994.10476841}{Distribution theory of runs: A Markov chain approach}. \emph{J. Amer. Statist. Assoc.} \textbf{89} (1994), 1050--1058.
\bibitem{GO} L. J. Guibas and A. M. Odlyzko. \doi{10.1016/0097-3165(81)90005-4}{String overlaps, pattern matching, and nontransitive games}. \emph{J. Combin. Theory Ser. A} \textbf{30} (1981), 183--208.
\bibitem{GK} R. K. Guy and P. A. Kelly. \doi{10.4153/CMB-1968-062-3}{The no-three-in-line problem}. \emph{Canad. Math. Bull.} \textbf{11} (1968), 527--531.
\bibitem{KMP} D. E. Knuth, J. H. Morris, Jr., and V. R. Pratt. \doi{10.1137/0206024}{Fast pattern matching in strings}. \emph{SIAM J. Comput.} \textbf{6} (1977), 323--350.
\bibitem{Li} S.-Y. R. Li. \doi{10.1214/aop/1176994578}{A martingale approach to the study of occurrence of sequence patterns in repeated experiments}. \emph{Ann. Probab.} \textbf{8} (1980), 1171--1176.
\bibitem{MRR} B. Mourrain, F. Rouillier and M.-F. Roy. \href{https://library.slmath.org/books/Book52/files/24roy.pdf}{The Bernstein basis and real root isolation}. MSRI Publ. \textbf{52} (2005), 459--478.
\bibitem{Penney} W. Penney. Problem 95: Penney's game. \emph{J. Recreational Math.} \textbf{2} (1969), 241.
\bibitem{archive} S. Riis. \emph{Which coins admit cyclic races? Technical companion, Lean proofs and computational certificates}. Version 1.0.0, Zenodo (2026). \href{https://doi.org/10.5281/zenodo.25448693}{doi:10.5281/zenodo.25448693}.
\bibitem{RP} S. Riis and M. Paterson. \href{https://arxiv.org/abs/2601.16580v2}{Coin flipping and waiting times paradoxes: Why fair coins are exceptional}. arXiv:2601.16580v2 (2026).
\end{thebibliography}
\end{document}